\documentclass[11pt]{article}
\usepackage[margin=1in]{geometry}
\usepackage{amsmath,amssymb,amsthm,booktabs}
\usepackage[hidelinks]{hyperref}
\newtheorem{theorem}{Theorem}
\newtheorem{lemma}[theorem]{Lemma}

\newtheorem{conjecture}[theorem]{Conjecture}
\newtheorem{definition}[theorem]{Definition}
\newtheorem{notation}[theorem]{Notation}
\newcommand{\F}{\mathbb F}
\newcommand{\Tr}{\operatorname{Tr}}
\title{A new family of abelian difference sets disproving the multiplier conjecture}
\author{Lukas K\"olsch\vspace{0.4cm} \\
University of South Florida \\\tt lukas.koelsch.math@gmail.com\vspace{0.4cm}}
\date{}
\begin{document}
\maketitle
\begin{abstract}
We construct an infinite family of difference sets in 
abelian groups with new parameters $(v,k,\lambda)$. This is the first infinite family with new parameters since 1997. The ambient group of our construction is the direct product of an elementary abelian $p$-group with a cyclic group. All members of this family have the property that there exists a prime $\ell$ satisfying $\ell\mid(k-\lambda)$ and $\ell \nmid v$ which is not a multiplier of the difference set. This disproves the multiplier conjecture for abelian difference sets going back to the work of Hall and Ryser in 1951. Our new construction can be seen as a combination of a McFarland difference set with a classical cyclic relative difference set.
\end{abstract}

\section{Introduction}

Let $G$ be a finite abelian group of order $v$, written additively.
A subset $D\subseteq G$ of size $k$ is a
\emph{$(v,k,\lambda)$ difference set} if every nonzero element
$g\in G$ has exactly $\lambda$ representations as $g=d-d'$ with
$(d,d')\in D^2$. The integer $n=k-\lambda$ is called the
\emph{order} of $D$. 
Throughout the paper, we assume that all difference sets are nontrivial,
that is, $1<k<v-1$. It is a simple fact that complements of difference sets are again difference sets.

The study of cyclic difference sets goes back at least to Kirkman,
who in 1857 investigated what he called perfect partitions and gave
examples that in modern terminology are cyclic difference sets with
$\lambda=1$~\cite{Kirkman1857}. In 1938, Singer showed that the
projective plane over $\mathbb F_q$ gives a cyclic
$(q^2+q+1,q+1,1)$ difference set for every prime power
$q$~\cite{Singer1938}. Bruck subsequently developed the theory of
difference sets in arbitrary finite groups and related them to regular
group actions on symmetric designs~\cite{Bruck1955}.

The following list covers, up to
complements, all currently known infinite families of parameter
triples $(v,k,\lambda)$ for nontrivial abelian difference sets, see~\cite{BJL}.
We write $S_j(q)=(q^j-1)/(q-1)$,
where $q$ is a prime power, and take $d\geq 1$.

\begin{itemize}
  \item \emph{Singer and Gordon--Mills--Welch}~\cite{Singer1938,GMW}.
  The parameters are $(S_{d+2}(q),S_{d+1}(q),S_d(q))$.

  \item \emph{Paley and twin prime power}~\cite{Paley1933,StantonSprott1958}.
  The parameters are $(v,(v-1)/2,(v-3)/4)$, with $v=q\equiv3\pmod4$
  in the Paley family and $v=q(q+2)$ in the twin-prime-power family,
  where $q$ and $q+2$ are odd prime powers.

  \item \emph{Menon/Hadamard}~\cite{Menon1962}.
  The parameters are $(4u^2,2u^2-u,u^2-u)$.

  \item \emph{McFarland}~\cite{McF}.
  The parameters are
  $(q^{d+1}(S_{d+1}(q)+1),\,q^dS_{d+1}(q),\,q^dS_d(q))$.

  \item \emph{Spence}~\cite{Spence1977}.
  The parameters are $(3s(3s-1)/2,\,s(3s+1)/2,\,s(s+1)/2)$,
  where $s=3^d$.

  \item \emph{Davis--Jedwab and Chen}.
  The parameters are $(4q^{2d}S_d(q^2),\,k,\,k-q^{4d-2})$, where
  $k=q^{2d-1}\bigl(2(q-1)S_d(q^2)+1\bigr)$.
  The Davis--Jedwab family is the case $q=2$~\cite{DavisJedwab1997}.
  Chen's ranges are powers of $2$, powers of $3$, and squares of odd
  prime powers~\cite{Chen1997,Chen1998}.
\end{itemize}

The first main contribution of this paper is the construction of an infinite family of abelian difference sets with new parameters.

An integer $s$ coprime to $v$ is called a \emph{numerical multiplier}, or just \emph{multiplier}, 
of $D$ if $sD=D+g$ for some $g\in G$, where
$sD=\{sd:d\in D\}$. Knowing a multiplier in advance
gives useful restrictions that can be used both to construct
difference sets and to rule out proposed parameters, and multipliers have been used extensively in the past for these purposes. For example, Hall and Ryser used the multiplier $7$
to construct a cyclic $(37,9,2)$ difference set~\cite[Example~1, p.~500]{HR} and Arasu showed the nonexistence of a $(352,27,2)$
abelian difference set by using the fact that such a difference set would necessarily have  $5$ as a multiplier~\cite{Arasu1989}. Further such examples can be found e.g. in~\cite{GordonSmallLambda}.

Hall introduced multipliers in his 1947 work on cyclic projective
planes, where $\lambda=1$~\cite{Hall1947}. In 1951 Hall and Ryser proved a multiplier
theorem for cyclic difference sets with arbitrary $\lambda$ and
raised the question of whether its size condition was essential
\cite[Theorem~3.1 and the discussion following it]{HR}.
The standard abelian form is the following, see e.g.
\cite[Result~1.1]{GS}.

\begin{theorem}[First Multiplier Theorem]
Let $D$ be a \((v,k,\lambda)\) difference set of order \(n\). If $\ell$ is a prime with $\ell\mid n$, $\ell\nmid v$,
and $\ell>\lambda$, then $\ell$ is a multiplier of $D$.
\end{theorem}

Hall strengthened this result for cyclic difference sets
\cite[Theorem~2.1, p.~976]{Hall1956}, and Menon extended Hall's
theorem to finite abelian groups~\cite{Menon1960}. The following
formulation is given in~\cite[Result~1.3]{GS}.

\begin{theorem}[Second Multiplier Theorem]
Let $D$ be a \((v,k,\lambda)\) difference set of order \(n\) in a finite abelian group \(G\) of exponent \(e\).  Suppose that $n_1\mid n$,
$\gcd(n_1,v)=1$, and $n_1>\lambda$. If an integer $s$ satisfies
\[
 s\equiv q^{a_q}\pmod e
\]
for some nonnegative integer $a_q$ for each prime $q\mid n_1$,
then $s$ is a multiplier of $D$.
\end{theorem}

In particular, one can take $n_1=\ell^a$ and $s=\ell$ when
$\ell^a\mid n$ and $\ell\nmid v$. This proves that $\ell$ is a
multiplier whenever $\ell^a>\lambda$, even if $\ell\le\lambda$.

McFarland obtained a different sufficient condition in 1970.
He showed that the inequality $n_1>\lambda$ in the Second
Multiplier Theorem can be replaced by a coprimality condition
involving $v$ and a function of $n/n_1$
\cite[Theorem~6]{McFMult}. For example, when $n/n_1=2$, his
condition is $\gcd(v,14)=1$, with the other hypotheses of the
theorem still in force. Leung, Ma, and Schmidt weakened
McFarland's coprimality condition in 2014 \cite{LMS}.
Gordon and Schmidt subsequently extended that result and used
it, together with a separate argument based on difference
systems, to study cases with $v<10^6$
\cite[Theorem~3.1 and Sections~4--5]{GS}.

The question originating in the work of Hall and Ryser asks
whether the size condition in the First Multiplier Theorem can
be dropped altogether, see e.g. \cite[Conjecture~1.2]{GS}. This
statement is known as the \emph{multiplier conjecture} for abelian
difference sets.
\begin{conjecture}[Multiplier conjecture]
Let $D$ be an abelian \((v,k,\lambda)\) difference set of order \(n\). Then every prime $\ell$ dividing $n$ with
$\ell\nmid v$ is a multiplier of $D$.
\end{conjecture}

The second main contribution of our paper is that we disprove the multiplier conjecture. In fact, we prove that every member of the new infinite family we construct gives a counterexample.

The paper is organized as follows. In Section~\ref{sec:assembly}, we introduce tools and auxiliary structures needed in our proofs. In particular, we recall McFarland difference sets and classical cyclic relative difference sets which are used in our new construction. In Section~\ref{sec:construction}, we prove the existence and the parameters of our new infinite family of difference sets (Theorem~\ref{thm:differenceset}). In Section~\ref{sec:multipliers}, we investigate the multipliers of this new family, culminating in the proof that the multiplier conjecture is false (Theorem~\ref{thm:counterexample}). In Section~\ref{sec:examples}, we compare our new family of difference sets to other difference sets and designs, and look at specific examples in this family. Finally, in Section~\ref{sec:conclusion}, we introduce and discuss a new conjecture on multipliers that implies the Second Multiplier Theorem, replacing the now disproven multiplier conjecture.

\section{Preliminaries and preparation}\label{sec:assembly}
We fix the following notation for the rest of the paper.
\begin{notation} \label{notation}
\leavevmode
\begin{itemize}
    \item $p$ is an odd prime,
    \item $r$ is an integer $r\geq 2$,
    \item $t=\frac{p^r-1}{p-1}=\ell^b$ for some prime $\ell$ and some integer $b\ge1$,
    \item $m\geq 2$ is an integer with $p\nmid m$,
    \item $Q=t^2$,
    \item $ N=Q^m-1$,
    \item $K=Q^{m-1}$,
    \item $M=1+Q+\cdots+Q^{m-1}$,
    \item $V=\F_p^r$,
    \item $C_i=\mathbb{Z}/i\mathbb{Z}$ is the cyclic group with $i$ elements, written additively.
\end{itemize}
\end{notation}
The difference set we will construct is a combination of a McFarland difference set and a classical cyclic relative difference set. We first recall the definition of a relative difference set. 

\begin{definition}\label{def:relative-difference-set}
Let $G$ be a finite group of order $uh$ with identity $1_G$,
and let $H$ be a subgroup of $G$ of order $h$. A subset
$R\subseteq G$ of size $k$ is an $(u,h,k,\lambda)$
\emph{relative difference set} in $G$ relative to $H$ if, for
every $g\in G$,
\[
\bigl|\{(x,y)\in R\times R \mid xy^{-1}=g\}\bigr|
=
\begin{cases}
k, & \text{if } g=1_G,\\
0, & \text{if } g\in H\setminus\{1_G\},\\
\lambda, & \text{if } g\in G\setminus H.
\end{cases}
\]
The subgroup $H$ is called the \emph{forbidden subgroup}.
\end{definition}
Clearly, an ordinary difference set is a relative difference set with trivial forbidden subgroup. 

\subsection{McFarland difference sets}
McFarland difference sets are classical examples of difference sets introduced by McFarland in 1973~\cite{McF}, see also~\cite[Theorem~VI.9.2, p.~364]{BJL}. We will introduce them here in the form that we need them later. 
Let $V=\F_p^r$, and let $H_1,\ldots,H_t$ be its distinct linear
hyperplanes, where $t=(p^r-1)/(p-1)$. For each $j$, choose a
nonzero linear form $f_j\colon V\to\F_p$ with kernel $H_j$.
For any $c_j\in\F_p$, the set $f_j^{-1}(c_j)$ is a coset of
$H_j$. Indeed, $f_j$ is surjective, so we may choose $u_j\in V$
with $f_j(u_j)=c_j$, and then $f_j^{-1}(c_j)=u_j+H_j$.

\begin{theorem}[McFarland difference sets]
\label{thm:mcfarland}
For arbitrary $c_1,\ldots,c_t\in\F_p$, the set
\begin{equation}\label{eq:McFarland}
 B=\bigcup_{j=1}^t \bigl(f_j^{-1}(c_j)\times\{j\}\bigr)
 \subseteq V\times C_{t+1}
\end{equation}
is a difference set with parameters
\[
 (v,k,\lambda)
 =\bigl(p^r(t+1),\ p^{r-1}t,\ p^{r-1}(t-p^{r-1})\bigr).
\]
\end{theorem}

To see how the choice of the $c_j$ enters McFarland's construction~\cite{McF},
take $(0,0),(u_1,1),\ldots,(u_t,t)$ as representatives of the
cosets of $V\times\{0\}$ in $V\times C_{t+1}$. The $j$th set in
McFarland's formula is then
\[
 (u_j,j)+(H_j\times\{0\})
 =f_j^{-1}(c_j)\times\{j\}.
\]
In particular, for each fixed $a\in\F_p$, we may replace every
$c_j$ by $a+c_j$ and obtain a difference set with the same parameters.

We will also use that $|f_j^{-1}(a)|=p^{r-1}$ for every $a\in\F_p$.
If $j\ne j'$, then $f_j$ and $f_{j'}$ have distinct kernels and
are therefore linearly independent. Hence the map
$u\mapsto(f_j(u),f_{j'}(u))$ is surjective onto $\F_p^2$, so
\[
 \bigl|f_j^{-1}(a)\cap f_{j'}^{-1}(b)\bigr|=p^{r-2}
 \qquad\text{for all }a,b\in\F_p.
\]
\subsection{Classical cyclic relative difference sets}

Choose a generator
$\gamma$ of $\F_{Q^m}^{\times}$. Under the isomorphism
$i\mapsto\gamma^i$ from $C_N$ to $\F_{Q^m}^{\times}$, the subgroup
$MC_N$ of multiples of $M$ corresponds to
$\langle\gamma^M\rangle=\F_Q^\times$. We write the classical
construction in terms of the exponents of the elements of trace one
\cite[Construction~VI.17.3, Eq.~(17.3.f), p.~459]{BJL}.

\begin{theorem}[Classical cyclic relative difference sets
  {see e.g. \cite[Lemma~4.4, pp.~235--236]{JK}}]
\label{thm:classical-rds}
The set
\[
 R=\{i\in C_N:\Tr_{\F_{Q^m}/\F_Q}(\gamma^i)=1\}
\]
is an $(M,Q-1,K,K/Q)$ relative difference set in $C_N$ with
forbidden subgroup $MC_N$. In particular, $|R|=K$, and for each
$s\in C_N$ the number of ordered pairs with difference $s$ is
\begin{equation}\label{eq:tracecounts}
 \#\{(i,i')\in R^2:i-i'=s\}
 =
 \begin{cases}
 K,   & s=0,\\
 0,   & s\in MC_N\setminus\{0\},\\
 K/Q, & s\notin MC_N.
 \end{cases}
\end{equation}
\end{theorem}
From now on, we will use $R$ to denote the relative difference set from Theorem~\ref{thm:classical-rds}.
We need a simple fact for these relative difference sets: 
\begin{lemma}\label{lem:reduction-injective}
Reduction modulo $M$ is injective on $R$.
\end{lemma}

\begin{proof}
Let $i,i'\in R$ have the same image in $C_M$. Then $i-i'\in MC_N$.
By Eq.~\eqref{eq:tracecounts}, no nonzero element of $MC_N$ occurs as
a difference of two elements of $R$. Thus $i-i'=0$ in $C_N$, so $i=i'$.
\end{proof}

\section{A new family of difference sets}\label{sec:construction}
Since $N=(t-1)(t+1)M$ and $p\mid t-1$, both $(t+1)M$ and $p$ divide
$N$. Thus two integer representatives of an exponent $i\in C_N$ have
the same residues modulo $(t+1)M$ and modulo $p$, and we can (and will) use slight abuse of notation and identify $i \in C_N$ automatically with its corresponding element in $C_{(t+1)M}$ and $C_p$ when needed. We will also identify $C_p$ with $\F_p$ (the base field of the vector space $V$) when necessary.

We first need a technical lemma.

\begin{lemma}\label{lem:offsets}
Let $a\in C_N$ with $M\nmid a$.
There are exactly $(t-1)K/Q$ ordered pairs $(i,i')\in R^2$ with
$i-i'=a$ in $C_{(t+1)M}$. Moreover, for each $b\in C_p$, exactly
$(t-1)K/(pQ)$ of these pairs satisfy $i-i'=b$ in $C_p$.
\end{lemma}

\begin{proof}
Each pair $(i,i')\in R^2$ has a difference $s=i-i'$ in $C_N$.
We want the pairs for which $s=a$ in $C_{(t+1)M}$. This equality
holds exactly when $s-a$ in $C_N$ is a multiple of $(t+1)M$.
Thus the possible differences are
\[
 s_d=a+d(t+1)M\quad\text{in }C_N,\qquad d=0,\ldots,t-2.
\]
In $C_M$ we have $s_d=a\ne0$ for every $d$, since $M$ divides
$(t+1)M$. By Eq.~\eqref{eq:tracecounts}, each fixed $s_d$ is the
difference of exactly $K/Q$ ordered pairs in $R^2$. Each pair has
a unique difference in $C_N$, so summing over the $t-1$ possible
differences gives $(t-1)K/Q$ pairs. This proves the first part of the lemma.

Now let us consider reduction mod $p$. We have $t=1+p+\cdots+p^{r-1}\equiv 1 \pmod p$.
Hence $t+1\equiv2\pmod p$, $Q=t^2\equiv1\pmod p$, and
$M=1+Q+\cdots+Q^{m-1}\equiv m\pmod p$. It follows that
 $s_d\equiv a+2md \pmod p$.

Since $p$ is odd and $p\nmid m$, multiplication by $2m$ permutes
$C_p$. Therefore in any run of $p$ consecutive indices $d$, the
values $s_d$ run through all elements of $\F_p$ exactly once.
There are $t-1$ indices, and $p\mid t-1$. For each $b\in C_p$,
exactly $(t-1)/p$ of the listed differences satisfy $s_d=b$ in
$C_p$. Each accounts for $K/Q$ ordered pairs, yielding
$(t-1)K/(pQ)$ pairs with the prescribed difference in $C_p$.
\end{proof}

We are now ready to give our difference set.
\begin{theorem} \label{thm:differenceset}
Under the hypotheses of Notation~\ref{notation} define
    for arbitrary $c_1,\ldots,c_t\in\F_p$
    \begin{equation}\label{eq:block}
D=\bigcup_{\substack{i\in R,\\1\le j\le t}}
\bigl\{(u,i+jM):u\in V,\ f_j(u)=i+c_j\bigr\}
\subseteq V\times C_{(t+1)M}.
\end{equation}
Here the $f_j \colon V\rightarrow \F_p$ are the linear forms of the McFarland difference set in Eq.~\eqref{eq:McFarland}, \(i+jM\) is evaluated in \(C_{(t+1)M}\), and \(i+c_j\) is evaluated in \(\mathbb F_p\). $D$ is a difference set in $G=V\times C_{(t+1)M}$ with parameters
\[
 (v,k,\lambda,n)=\bigl(p^r(t+1)M,\ p^{r-1}tK,\ p^{r-1}(t-p^{r-1})K,\ p^{2r-2}K\bigr).
\]
\end{theorem}
\begin{proof}
We start by computing $k$. We will show that all sets in Eq.~\eqref{eq:block} for distinct $(i,j)$ are disjoint. So assume $i_1+j_1M=i_2+j_2M$. 
Reduction modulo $M$ gives $i_1\equiv i_2 \pmod M$, and since reduction modulo $M$ is injective on $R$ by Lemma~\ref{lem:reduction-injective}, we have $i_1=i_2$.  Thus $j_1M\equiv j_2M \pmod{(t+1)M}$, so $j_1\equiv j_2\pmod{t+1}$, and finally $j_1=j_2$ since both are at most $t$. Thus all pairs $(i,j)$ yield disjoint sets as claimed. All sets are of size $p^{r-1}$ since all $f_j$ are surjective onto $\F_p$ and the kernel of each $f_j$ has size $p^{r-1}$. We thus have in total $k=|D|=p^{r-1}t|R|=p^{r-1}tK$.

Let us now compute $\lambda$. Fix a nonzero difference $(w,z)$. We count the number of solutions of
\begin{equation} \label{eq:differences}
    (u_1,i_1+j_1M)+(w,z)=(u_2,i_2+j_2M),
\end{equation}

where $f_{j_1}(u_1)=i_1+c_{j_1}$ and $f_{j_2}(u_2)=i_2+c_{j_2}$. 
A solution immediately implies that $u_2=u_1+w$.

First consider the case $z\in MC_{(t+1)M}$, and write $z=\delta M$ with $\delta\in C_{t+1}$.
Considering the second coordinate in Eq.~\eqref{eq:differences}, we get $i_1\equiv i_2 \pmod{M}$, hence $i_1=i_2=:i$ by Lemma~\ref{lem:reduction-injective}. We thus get a solution for Eq.~\eqref{eq:differences} if and only if $j_1+\delta \equiv j_2 \pmod{t+1}$, $f_{j_1}(u_1)=i+c_{j_1}$ and $f_{j_2}(u_1+w)=i+c_{j_2}$. For each fixed $i$ the count is exactly the difference count of the difference $(w,\delta)$ of a McFarland difference set with parameters $(p^r(t+1),p^{r-1}t,p^{r-1}(t-p^{r-1}))$, see Theorem~\ref{thm:mcfarland}.
Summing over all $i$ (recall $|R|=K$) gives exactly $Kp^{r-1}(t-p^{r-1})$ solutions for Eq.~\eqref{eq:differences}.

Now consider the case $z\notin MC_{(t+1)M}$. Fix an ordered pair
of indices $(j_1,j_2)$. The second coordinate in
Eq.~\eqref{eq:differences} gives
\[
 i_2-i_1\equiv z+(j_1-j_2)M \pmod{(t+1)M}.
\]
Choose $a\in C_N$ whose image in $C_{(t+1)M}$ is the right-hand
side. Since $z\not\equiv 0 \pmod M$, we also have $a\not\equiv 0 \pmod M$.
By Lemma~\ref{lem:offsets}, there are exactly $(t-1)K/Q$ ordered
pairs $(i_1,i_2)\in R^2$ satisfying this equation.

For each such pair, the first coordinate in Eq.~\eqref{eq:differences}
gives $u_2=u_1+w$. Thus the remaining conditions are
\[
 f_{j_1}(u_1)=i_1+c_{j_1},\text{ and }
 f_{j_2}(u_1)=i_2+c_{j_2}-f_{j_2}(w).
\]
If $j_1\ne j_2$, the two forms have distinct kernels. Hence the two equations have exactly
$p^{r-2}$ solutions for $u_1$ for each pair $(i_1,i_2)$. The total contribution
for this choice of $(j_1,j_2)$ is
\[
 \frac{(t-1)K}{Q}p^{r-2}.
\]

If $j_1=j_2=:j$, the two equations agree exactly when
$i_2-i_1=f_j(w)$ in $\F_p$. By Lemma~\ref{lem:offsets}, exactly
$(t-1)K/(pQ)$ of the exponent pairs satisfy this condition.
For each of them the single equation for $u_1$ has $p^{r-1}$
solutions. Thus the total is in this case again
\[
 \frac{(t-1)K}{pQ}\,p^{r-1}
 =\frac{(t-1)K}{Q}\,p^{r-2}.
\]

Summing over the $t^2=Q$ ordered pairs $(j_1,j_2)$ gives
\[
 t^2\frac{(t-1)K}{Q}\,p^{r-2}
 =Kp^{r-1}(t-p^{r-1}),
\]
where we used $t-1=p(t-p^{r-1})$. This is the same count as in the
first case. Therefore every nonzero difference occurs exactly
$\lambda=Kp^{r-1}(t-p^{r-1})$ times. Finally, $n=k-\lambda=p^{2r-2}K$.
\end{proof}
\section{Multipliers of the new difference set and the multiplier conjecture}\label{sec:multipliers}
\begin{theorem}\label{thm:mult}
    Every multiplier $s$ of the difference set constructed in Theorem~\ref{thm:differenceset} satisfies $s\equiv 1\pmod{t+1}$.
\end{theorem}
\begin{proof}
Let $S$ be the image of $R$ in $C_{(t+1)M}$. Reduction modulo $M$
is injective on $S$. Indeed, if two elements of $S$ have the same
image in $C_M$, their preimages in $R$ also agree modulo $M$.
But reduction modulo $M$ is injective on $R$ by Lemma~\ref{lem:reduction-injective}, implying
equality of the two elements of $S$. So $|S|=|R|=K$.

For each $y\in C_{(t+1)M}$, let
\[
 A_y=\{u\in V:(u,y)\in D\}.
\]
By Eq.~\eqref{eq:block}, $A_y$ is empty unless $y=i+jM$ for some
$i\in R$ and $1\le j\le t$. So suppose that $y=i+jM$. As shown in
the proof of Theorem~\ref{thm:differenceset}, the pair $(i,j)$ is
uniquely determined by $y$. Hence
\[
 A_y=\{u\in V:f_j(u)=i+c_j\}.
\]
Since $f_j$ is surjective, choose $u_0\in V$ with
$f_j(u_0)=i+c_j$. Then $u\in A_y$ if and only if
$f_j(u-u_0)=0$. Since $\ker f_j=H_j$, this gives
\[
 A_y=u_0+H_j.
\]

Suppose now $s$ is a multiplier of $D$, i.e. $sD=D+(w,z)$ for some $(w,z)\in V\times C_{(t+1)M}$ where $s$ is coprime to $|G|$. Thus, $s$ acts on
$V$ as a scalar multiplication, in particular it leaves subspaces of $V$ invariant.
The image of the coset $u+H_j$ under multiplication by $s$ is thus
$su+H_j$, since $sH_j=H_j$. Since multiplication by $s$ is a bijection on $C_{(t+1)M}$,
for each $y\in C_{(t+1)M}$ and $x\in V$ we have
\[
\begin{aligned}
 x\in sA_y
 &\iff (x,sy)\in sD\\
 &\iff (x-w,sy-z)\in D\\
 &\iff x\in w+A_{sy-z},
\end{aligned}
\]
using $sD=D+(w,z)$.
Thus $sA_y=w+A_{sy-z}$.

Now write again $y=i+jM$ with $i\in R$ and $1\le j\le t$. Since
$A_y=u_0+H_j$ is nonempty, $A_{sy-z}$ is also nonempty.
By Eq.~\eqref{eq:block}, there are $i'\in R$ and $1\le j'\le t$
such that $sy-z=i'+j'M$ in $C_{(t+1)M}$. Write again
$A_{sy-z}=u_1+H_{j'}$. Then
\[
 su_0+H_j=sA_y=w+A_{sy-z}=w+u_1+H_{j'},
\]
so necessarily $j=j'$. Expanding $sy-z=i'+j'M$ with $y=i+jM$ and setting $j=j'$ gives
\[
 s(i+jM)\equiv i'+jM+z \pmod{(t+1)M}
\]
for all $i\in R$, $1\leq j\leq t$.
For fixed $j$, letting $i$ run through $R$ gives
$sS+sjM\subseteq S+jM+z$. Both sets have size $K$, since
multiplication by $s$ is a bijection on
$C_{(t+1)M}$. Therefore
\[
 sS+sjM=S+jM+z
\]
for all  $1\leq j\leq t$.
Taking $j=1$ and $j=2$ gives, respectively, $sS+sM=S+M+z$ and $ sS+2sM=S+2M+z$. Solving both for $sS$ gives
\[
 S+z+(1-s)M=S+z+(2-2s)M,
\]
so $S+(s-1)M=S$.

Now choose $x\in S$. By what we just derived, this implies $x+(s-1)M\in S$.  These two elements
have the same image in $C_M$. But we showed that reduction
modulo $M$ is injective on $S$, so we necessarily have $x+(s-1)M=x$ in $C_{(t+1)M}$.
Thus $(t+1)M\mid(s-1)M$, which gives $t+1\mid s-1$.
\end{proof}

We can use Theorem~\ref{thm:mult} to disprove the multiplier conjecture.

\begin{theorem}\label{thm:counterexample}
    Let $D$ be the difference set in $V\times C_{(t+1)M}$ defined in Theorem~\ref{thm:differenceset} with parameters $$(v,k,\lambda,n)=\bigl(p^r(t+1)M,\ p^{r-1}tK,\ p^{r-1}(t-p^{r-1})K,\ p^{2r-2}K\bigr).$$ Then $\ell\mid n$, $\ell \nmid v$, but $\ell$ is not a multiplier of $D$. This disproves the multiplier conjecture.
\end{theorem}
\begin{proof}
    Recall $t=\ell^b$ by Notation~\ref{notation}. Then $\ell\mid K\mid n$. Furthermore, $p\ne\ell$ (since \(t\equiv1\pmod p\) and \(\ell\mid t\)) and  $t+1\equiv M\equiv1\bmod\ell$
    gives $\ell\nmid v$. But $1<\ell<t+1$ by definition of $\ell$, so $\ell$ cannot be a multiplier of $D$ by Theorem~\ref{thm:mult}. 
\end{proof}

\section{Examples, existence, and relations}\label{sec:examples}
Not all possible values of $p,r,m$ lead to a difference set of the form shown in Theorem~\ref{thm:differenceset}, since the condition
that $t=(p^r-1)/(p-1)$ has to be a prime power (see Notation~\ref{notation}) is quite restrictive. However, each such pair $(p,r)$ gives an infinite family of difference sets since each such pair allows infinitely many choices of $m$. 
The first case that gives us examples is the choice $p=3$, $r=2$. Indeed, then $t=4=2^2$ with $\ell=2$. This gives us a difference set in $\F_3^2\times C_{5M}$ where $M=1+16+\dots+16^{m-1}$ for any $m\geq 2$ with $3\nmid m$. The smallest case is the case $m=2$ which yields a $(765,192,48)$ difference set in $\F_3^2\times C_{5\cdot 17}\cong C_3\times C_{255}$.  The existence of such a  difference set in $C_3\times C_{255}$
was listed as open in a survey by Gordon and Schmidt~\cite[Table~2]{GS} as well as the La Jolla Difference Sets
Repository~\cite{Gordon}.

The admissible values of $(p,r)$, where $t$ is a prime power, with \(p\le 17\) and \(2\le r\le 7\) are \[
\begin{aligned}
(p,r)\in\{\, &(3,2), (3,3), (3,5), (3,7),(5,3), (5,7),(7,2), (7,5),\\
             &(13,5), (13,7),(17,3), (17,5), (17,7)\,\},
\end{aligned}
\]
which can be confirmed with a simple computer search. In~\cite{JZ}, the authors investigate when $p^2+p+1$ is a prime. It is shown that there are \(129{,}294{,}308\) primes \(p\le10^{11}\) for which \(p^2+p+1\) is prime, giving many other examples for the construction of difference sets with $r=3$ and $\ell$ a large prime, see \cite[Table~1]{JZ}. This also shows that the value $\ell$ that disproves the multiplier conjecture is not necessarily small.

It is easy to show that our family of difference sets are new in the sense that none of its members are contained in any of the known infinite families of difference sets. For the parameters of the known families, we refer back to the introduction. 
\begin{theorem}\label{thm:outside-classical-families}
The difference sets constructed in Theorem~\ref{thm:differenceset} as well as their complements have parameters which differ from those of the
Hadamard, McFarland, Spence, Davis--Jedwab, Chen, Singer, GMW,
Paley, and twin prime power families.
The parameters of the difference sets in Theorem~\ref{thm:differenceset} also cannot occur for any difference set in the additive group
of a finite field.
\end{theorem}

\begin{proof}
For Menon, McFarland, Spence, Davis--Jedwab, and Chen parameters,
every prime divisor of $n$ divides $v$. In our family, however,
$\ell\mid n$ and $\ell\nmid v$. For Singer parameters, including
Gordon--Mills--Welch parameters, one has $n=q^d$ and
$v=S_{d+2}(q)\equiv1\pmod q$. For Paley--Hadamard parameters one has
$v=4n-1$. Thus $\gcd(v,n)=1$ in both cases, whereas $p$ divides
both $v$ and $n$ in our family. These comparisons also apply to
complements, since complementation preserves $v$ and $n$.

Since $p$ is odd, $v$ has at least two
distinct prime divisors and hence cannot be the order of a finite
field.

Finally, $D$ and its complement have the same $v$, the same $n$,
and the same multipliers. Thus the same proof applies to the complement of $D$.
\end{proof}
\subsection{Connections to symmetric designs}
It is well known that a $(v,k,\lambda)$ difference set $D$ in an abelian group $G$ gives
rise to a symmetric $2$-$(v,k,\lambda)$ design, called the
\emph{development} of $D$. Its points are the elements of $G$, and
its blocks are the translates $D+g$ with $g\in G$. Conversely, if an abelian group acts regularly
on the points and blocks of a symmetric design, then, after
identifying the points with the group elements, any one block is a
difference set and its translates give all the blocks~\cite[Theorem~VI.1.6]{BJL}. 
Jungnickel and Pott had already constructed symmetric designs with
the parameters of our difference set family~\cite{JP}. Ma and Schmidt subsequently asked
whether designs in this parameter series admit a regular
automorphism group~\cite[Section~3]{MS}.
Theorem~\ref{thm:differenceset} gives an affirmative answer for every
choice of parameters satisfying its hypotheses, showing that such a group can even be abelian. 
 From a design-theoretic perspective, the novelty is then that symmetric designs with such parameters exist that allow a regular action of an abelian group on points and blocks. We also note that the construction of Ionin~\cite{Ionin} of symmetric designs with such parameters works in some ways similar to the construction method here by using a McFarland difference set as a "base", and partially served as inspiration for this work.
\section{A new multiplier conjecture}\label{sec:conclusion}
Since the multiplier conjecture is now proven false, it is of course interesting if there is a natural weaker version of the conjecture that includes and unifies the known multiplier theorems that excludes the family we presented in this paper. 

There is a considerable body of work proving the multiplier conjecture for many types of difference sets (see \cite{GS}), and now with this explicit family of counterexamples, it might be worthwhile to investigate such a possible conjecture. We propose (tentatively) the following new conjecture:
\begin{conjecture}[Weaker multiplier conjecture]\label{conj:coprime-part}
Let $D$ be a $(v,k,\lambda)$ difference set in a finite abelian
group, and let $a$ be the largest divisor of $n=k-\lambda$
that is coprime to $v$. If $a>\lambda$, then every prime
dividing $a$ is a multiplier of $D$.
\end{conjecture}

This conjecture is a stronger version of the second multiplier theorem (and thus also the first multiplier theorem):
\begin{lemma}
    Conjecture~\ref{conj:coprime-part} implies the Second Multiplier Theorem.
\end{lemma}
\begin{proof}
Let $s$ and $n_1$ satisfy the hypotheses of the Second Multiplier
Theorem. Since $n_1\mid n$ and $\gcd(n_1,v)=1$, we have $n_1\mid a$,
where $a$ is the largest divisor of $n$ coprime to $v$. Thus
$a\geq n_1>\lambda$. Choose a prime $q\mid n_1$. Then $q\mid a$,
so Conjecture~\ref{conj:coprime-part} gives that $q$ is a multiplier
of $D$. By hypothesis, $s\equiv q^j\pmod{\exp(G)}$ for some $j\geq 0$.
Hence $sD=q^jD$, which is a translate of $D$ since every nonnegative
power of a multiplier is again a multiplier.
\end{proof}

Furthermore, Conjecture~\ref{conj:coprime-part} is not falsified by the difference sets constructed in Theorem~\ref{thm:differenceset}. Indeed, by  Theorem~\ref{thm:differenceset}, such a difference set has $n=p^{2r-2}K$. Since $p\mid v$
and $K$ is a power of the prime $\ell\nmid v$, the largest divisor
of $n$ coprime to $v$ is $a=K$. But
\[
\lambda=Kp^{r-1}(t-p^{r-1})\ge K=a,
\]
since $t-p^{r-1}=1+p+\cdots+p^{r-2}\ge1$. Thus no member of the
family satisfies the hypothesis $a>\lambda$ of
Conjecture~\ref{conj:coprime-part}.


\subsection*{Declaration of AI use}
Artificial intelligence (ChatGPT 6) was used to write code to find the smallest example of this difference set. The author then used the structure of this example and, again with assistance of the AI, was able to construct the infinite family exhibited here. AI was further used for light editing and proofreading of this manuscript. The author takes full responsibility for the content of this paper. 
\subsection*{Note} This article was merged with the article \url{https://arxiv.org/abs/2612.09665} with Tao Feng, Lihong Kang, Bernhard Schmidt, Qing Xiang. This preprint is considered superseded by that manuscript. 
\bibliographystyle{plain}
\bibliography{references}
\end{document}